\documentclass[11pt,reqno]{amsart}
\usepackage[T1]{fontenc}
\usepackage[letterpaper,textwidth=6.05in,textheight=8.85in,centering]{geometry}
\usepackage{lmodern,amssymb}
\usepackage[expansion=false]{microtype}
\usepackage[hidelinks,bookmarksnumbered]{hyperref}
\hypersetup{pdftitle={Stein-fillable cyclic branched covers of transverse knots without quasipositive braid representations},pdfauthor={}}
\newtheorem{theorem}{Theorem}[section]
\newtheorem{lemma}[theorem]{Lemma}
\theoremstyle{remark}
\newtheorem{remark}{Remark}[section]
\DeclareMathOperator{\slink}{sl}
\DeclareMathOperator{\Mod}{Mod}
\newcommand{\Z}{\mathbb Z}
\newcommand{\std}{\mathrm{std}}
\newcommand{\doi}[1]{\href{https://doi.org/#1}{\nolinkurl{#1}}}

\begin{document}
\title[Stein-fillable covers of transverse knots]{Stein-fillable cyclic branched covers of transverse knots without quasipositive braid representations}

\author{Wenbiao Liu}
\address{School of Mathematical Sciences, East China Normal University, Shanghai 200241, China.}
\email{52300155012@stu.ecnu.edu.cn}

\author{Shangjun Shi}
\address{School of Mathematical Sciences, East China Normal University, Shanghai 200241, China.}
\email{52280155010@stu.ecnu.edu.cn}

\date{}
\begin{abstract}
We construct transverse knots in the standard contact three-sphere whose double and triple cyclic branched covers are both Stein fillable with their induced contact structures. The knots have seven-strand braid representatives and self-linking numbers \(-36n-1\) for \(n\ge1\). These numbers exclude quasipositive braid representatives in the given transverse isotopy classes and give slice--Bennequin gaps of at least \(36n\). The first knot therefore gives negative answers to all three parts of Hedden's Problem~1.64 in the K3 problem list.
\end{abstract}
\maketitle

\section{Introduction}\label{sec:intro}
Let \(L\) be a positively transverse link in the standard contact three-sphere \((S^3,\xi_{\std})\). For \(d\ge2\), write \((\Sigma_d(L),\xi_d(L))\) for the cyclic \(d\)-fold cover of \(S^3\) branched along \(L\), equipped with its induced contact structure. Each positive meridian of \(L\) acts on the sheets by addition of \(1\) in \(\Z/d\). Away from the ramification locus the covering map pulls back the contact planes. The standard modification of the pulled-back contact form near that locus defines \(\xi_d(L)\) up to isotopy \cite[Section~2.5]{hkp}. A braid is \emph{quasipositive} if it is a product of conjugates of positive Artin generators. Harvey, Kawamuro and Plamenevskaya proved that quasipositivity of a transverse braid representative implies Stein fillability of the induced contact structure in every degree \(d\ge2\) \cite[Theorem~1.3]{hkp}.

Hedden asks for converses in Problem~1.64 of the K3 problem list \cite[page~62]{k3}. Part~(a) asks whether Stein fillability of the double cover forces the transverse isotopy class of \(L\) to contain a quasipositive braid closure. Part~(b) asks the same question assuming fillability in \emph{some} degree \(d>2\). Part~(c) asks whether fillability forces equality in the slice--Bennequin inequality for the given transverse link. For a knot, the inequality bounds the self-linking number \(\slink(L)\) above by \(2g_4(L)-1\), where \(g_4\) is the smooth slice genus \cite[Section~3]{rudolph}.

Write \(B_j\) for the braid group on \(j\) strands, with positive Artin generators \(\sigma_1,\ldots,\sigma_{j-1}\). Put \(\rho_j=\sigma_1\cdots\sigma_{j-1}\) and \(D_j=\rho_j^j\), the positive full twist. We include \(B_j\) in \(B_7\) on the first \(j\) strands for \(j\le7\). For a braid \(\beta\), let \(\widehat{\beta}\) denote its transverse closure about the standard braid axis.

\begin{theorem}\label{thm:main}
For each integer \(n\ge1\), let \(L_n=\widehat{\gamma_n}\), where
\begin{equation}\label{eq:braid}
                    \gamma_n=D_7^{12n}D_6^{-18n}\rho_7 .
\end{equation}
Then \(L_n\) is a knot and has the following properties.
\begin{enumerate}
\item Both \((\Sigma_2(L_n),\xi_2(L_n))\) and \((\Sigma_3(L_n),\xi_3(L_n))\) are Stein fillable.
\item The transverse isotopy class of \(L_n\) contains no quasipositive braid closure.
\item Its self-linking number is \(-36n-1\), and
\[
                 (2g_4(L_n)-1)-\slink(L_n)\ \ge\ 36n .
\]
\end{enumerate}
In particular \(L_1\) answers parts \textup{(a)}, \textup{(b)} and \textup{(c)} in the negative.
\end{theorem}

The inner block \(D_6^{-18n}\) forces \(\slink(L_n)<-1\). Two facts explain this threshold. A quasipositive braid whose closure is a knot has self-linking number at least \(-1\), regardless of its strand number (Lemma~\ref{lem:sl}). Also \(2g_4(L_n)-1\ge-1\). Since self-linking is invariant under transverse isotopy, one calculation excludes every quasipositive representative of \(L_n\) and bounds its slice--Bennequin gap without computing its slice genus.

The choice of six inner strands and seven strands in total serves a different purpose on the covering pages. Both \(2\) and \(3\) divide \(6\), while both are coprime to \(7\). Thus the inner twist lifts along \(d\) distinct curves, and the outer block \(D_7^{12n}\) lifts to \(12n/d\) right-handed boundary twists. The even-chain relation supplies enough positive twists along each specified inner curve to cancel its negative exponent. This yields a positive factorization on each page lifted from the braid axis. In degree two, Ito and Kawamuro showed that a positive factorization on this particular page forces quasipositivity for braids on at most four strands \cite[Theorem~3.2]{ik}. Theorem~\ref{thm:main} exhibits the failure of that implication on seven strands.

\begin{remark}\label{rem:bw}
Parts (a) and (c), including an unbounded gap in degree two, already follow from Brejevs and Wand \cite[Section~3]{bw} . Indeed, for an integer $k \ge 1$, let
\[
  \beta_k=(\sigma_1\sigma_2)^6\sigma_1^5\sigma_2^{-(15+k)}\in B_3.
\]
Then \((\Sigma_2(\hat \beta_k),\xi_2(\hat \beta_k))\) is Stein fillable and hence serves as a counterexample to both (a) and (c). 
\end{remark}

The methods developed in this paper can be extended to any integer \(d\ge 2\); that is, one can find a link \(L\) with no quasipositive braid representative such that $(\Sigma_d(L),\xi_d(L))$ is Stein fillable. 

Section~\ref{sec:prelim} gives the filling criterion, the lift of the braid factors and the factorization with a prescribed twist. Section~\ref{sec:proof} constructs the two fillings and computes the self-linking obstruction.

\subsection*{AI declaration}

In this paper, we used OpenAI Codex to assist in searching for counterexamples, revising the structure and English exposition, and locating and checking the references. We independently verified the counterexamples and their proofs in full. We take full responsibility for the entire content of the paper. 

\section{Preliminaries}\label{sec:prelim}
\subsection{Contact structures, self-linking and open books}\label{sec:contact}
A positive cooriented contact structure \(\xi\) on an oriented three-manifold \(Y\) is a plane field \(\ker\alpha\) with \(\alpha\wedge d\alpha>0\). An oriented link \(L\) is positively transverse if \(\alpha\) is positive on its oriented tangent. In \(S^3\), take a Seifert surface for \(L\) and displace \(L\) along a nowhere-zero section of \(\xi\) over that surface. The linking number with this push-off is \(\slink(L)\), an invariant of transverse isotopy. Rudolph's slice--Bennequin inequality \cite[Section~3]{rudolph} gives \(\slink(L)\le-\chi(F)\) for every smooth, compact, oriented, properly embedded surface \(F\subset B^4\) with oriented boundary \(L\) and no closed components. For a knot such a surface is connected, and minimizing its genus gives \(g_4(L)\).

An abstract open book consists of a compact oriented page \(S\) with nonempty boundary and a monodromy \(h\) fixing a boundary collar. Use the mapping torus \((S\times[0,1])/\bigl((x,1)\sim(h(x),0)\bigr)\). For each boundary circle \(C\subset\partial S\), glue in \(C\times D^2\) so that its meridian \(\{x\}\times\partial D^2\) is the time circle at \(x\in C\). The cores \(C\times\{0\}\) form the binding. The open book supports a contact structure if, after isotopy, the structure admits a defining contact form positive on the oriented binding, with exterior derivative positive on the interiors of the oriented pages. The supported contact structure is unique up to isotopy \cite[Definition~3.4 and Proposition~3.18]{etnyre}. The braid axis is the binding of the disk open book used below. The branch link meets the disk pages transversely.

\subsection{Stein fillings and positive factorizations}\label{sec:stein}
A Stein filling of \((Y,\xi)\) is a compact Stein domain \(W\) of complex dimension two with a contactomorphism from its boundary, with the field of complex tangencies, to \((Y,\xi)\). Write \(S_{g,b}\) for the compact connected oriented surface of genus \(g\) with \(b\) boundary components. Write \(\Mod(S)\) for the group of isotopy classes of orientation-preserving diffeomorphisms fixing the boundary pointwise, with isotopies relative to the boundary. For a simple closed curve \(a\) in the interior, \(t_a\) denotes the right-handed Dehn twist. We compose maps with the rightmost factor acting first.

We use the sufficient direction of Giroux's open-book criterion, in the form stated by Etnyre \cite[Theorem~5.11]{etnyre}. The homological hypothesis below makes the Lefschetz fibration associated to the given factorization allowable.

\begin{theorem}[Positive allowable filling criterion]\label{thm:stein}
Suppose an open book \((S,h)\) supports \((Y,\xi)\). If \(h\) is a product of right-handed Dehn twists about curves nonzero in \(H_1(S;\Z)\), then \((Y,\xi)\) is Stein fillable.
\end{theorem}
\begin{proof}
The ordered twist curves give the vanishing cycles of a Lefschetz fibration over the disk: attach a two-handle to \(S\times D^2\) for each curve on a successive boundary page, with framing one less than its page framing. The twists are right-handed and the cycles are homologically nonzero, so the fibration is positive and allowable. Its total space admits a compatible Stein structure by Loi and Piergallini \cite[Theorem~2.2 and its proof]{lp}. The boundary open book has page \(S\) and monodromy \(h\). A homologically nonzero simple closed curve can be realized as Legendrian on its own page with contact framing equal to the page framing. Contact surgery with coefficient \(-1\) along that curve then composes the monodromy with the corresponding right-handed twist \cite[Theorem~5.7 and the proof of Theorem~5.11]{etnyre}. Thus the Stein boundary carries the contact structure supported by \((S,h)\), which is \(\xi\).
\end{proof}

\subsection{The braid group lifting homomorphism}\label{sec:lifts}
For \(\beta\in B_s\) let \(e(\beta)\) denote the exponent sum, the homomorphism taking each positive Artin generator to \(1\).

\begin{lemma}[Closed-braid self-linking]\label{lem:sl}
For \(\beta\in B_s\) one has \(\slink(\widehat\beta)=e(\beta)-s\).
If \(\beta\) is quasipositive and its closure is a knot, then \(\slink(\widehat\beta)\ge-1\).
\end{lemma}
\begin{proof}
The formula is Bennequin's closed-braid formula \cite[Section~16, page~126]{bennequin}. If \(\beta\) is a product of \(k\) conjugates of positive generators, then \(e(\beta)=k\). Each conjugate induces a transposition of the \(s\) strands. The cycles of the endpoint permutation correspond to the components of the closure. Multiplication by a transposition changes the number of cycles by one, whereas the identity has \(s\) cycles and a knot has one. Hence \(k\ge s-1\) and \(k-s\ge-1\).
\end{proof}

Let \(D\) be an oriented disk with a set \(P\) of seven marked interior points. Arrange the seven points in order along an interval. Identify \(B_7=\Mod(D,P)\) by sending each \(\sigma_i\) to the positive half-twist along the subarc joining points \(i\) and \(i+1\). The disk maps may permute \(P\) and fix \(\partial D\) pointwise. For \(d\in\{2,3\}\), let \(p_d:S_d\to D\) be the cyclic branched cover determined off \(P\) by sending each positive meridian to \(1\in\Z/d\). The cover over \(D\setminus P\) is connected since the monodromy of a meridian acts transitively on the sheets. A positively oriented simple loop enclosing \(j\) points acts on the sheets by addition of \(j\). Its inverse image therefore has \(\gcd(d,j)\) components of degree \(d/\gcd(d,j)\). Since \(7\) is coprime to \(d\), the page has one boundary component. Riemann--Hurwitz yields
\[
             \chi(S_d)=d-7(d-1),\qquad S_d\cong S_{3(d-1),1}.
\]
Write \(c\) for the boundary of a small regular neighborhood of the five standard arcs joining the first six points. This is the boundary of the subdisk supporting our inclusion \(B_6\hookrightarrow B_7\), and \(D_6=t_c\) in \(\Mod(D,P)\). The analogous full twist \(D_7\) is a twist parallel to the boundary of \(D\).

\begin{lemma}[Lift of the seven-strand braid factors]\label{lem:lift}
For \(d\in\{2,3\}\), there is a boundary-fixing lift homomorphism
\(\Psi_d:B_7\to\Mod(S_d)\). For any \(\beta\in B_7\), the open book \((S_d,\Psi_d(\beta))\) supports \(\xi_d(\widehat\beta)\). The image of each \(\sigma_i\) is a product of \(d-1\) right-handed twists about nonseparating curves. If \(\delta\) is parallel to \(\partial S_d\), then, for every integer \(q\),
\begin{equation}\label{eq:outer}
                 \Psi_d(D_7^{dq})=t_\delta^{q}.
\end{equation}
The standard curve \(c\) has \(d\) disjoint lifts \(u_1,\ldots,u_d\), each of degree one. Every \(u_i\) is nonseparating, and
\begin{equation}\label{eq:inner}
                 \Psi_d(D_6)=\prod_{i=1}^{d}t_{u_i}.
\end{equation}
\end{lemma}

\begin{proof}
We recall the boundary-fixing lift of Ito and Kawamuro \cite[Section~2]{ik}. Every braid preserves the covering homomorphism on \(\pi_1(D\setminus P)\), since it takes a positive meridian to a conjugate of a positive meridian. Requiring a chosen point over \(\partial D\) to be fixed selects a unique lift. The lifted boundary circle is connected, so the lift fixes it pointwise. The lift extends over the ramification points. Isotopies relative to the boundary lift with the same normalization, and uniqueness makes the lift multiplicative. Lifting the disk open book about the braid axis gives precisely the open book supporting the induced contact structure \cite[Sections~2.5 and~3.1]{hkp}.

A positive half-twist lifts to an ordered product of \(d-1\) right-handed Dehn twists along a chain \cite[Lemma~3.1]{hkp}. When \(d=3\), the disk containing the two relevant points lifts to a one-holed torus. Its two chain curves meet transversely once, so each has a dual curve of algebraic intersection \(\pm1\) in \(S_d\). When \(d=2\), the lift of the arc joining the two points is the twist curve. Choose a generating arc adjacent to it that shares just one endpoint. Their interiors are disjoint, and the local model \(w\mapsto w^2\) at that endpoint makes their lifts transverse there, with no other intersection. This proves nonseparation also in degree two.

An annulus supporting the outer full twist lifts to a single annulus of degree \(d\). Choose angular coordinates \(\theta=d\widetilde\theta\) and a radial twist function \(f\) running from \(0\) at the outer edge to \(1\) at the inner edge, with the angular convention for a right-handed twist. The map \(D_7^d\) adds \(2\pi d f\) to \(\theta\), so its normalized lift adds \(2\pi f\) to \(\widetilde\theta\). This is one right-handed twist and extends by the identity off the lifted annulus. Taking its \(q\)-th power proves \eqref{eq:outer}.

For the inner full twist, \(6=0\) in \(\Z/d\). Its supporting annulus therefore lifts to \(d\) annuli of degree one. On each the lift is one right-handed twist, and these representatives extend by the identity on the complement. This gives \eqref{eq:inner}. The covers of both sides of \(c\) are connected: the inner disk contains six branch points and the outer annulus contains the seventh, so each side contains a meridian acting transitively on the sheets. Cutting along just one \(u_i\) leaves these two pieces joined along the other \(d-1\) circles. Hence every \(u_i\) is nonseparating.
\end{proof}

Loi and Piergallini use the even-chain relation to absorb one negative twist about a prescribed nonseparating curve \cite[Lemma~3.3 and the proof of Corollary~3.5]{lp}. The following count from the same relation suffices for both of our covering pages.

\begin{lemma}[A prescribed twist factor]\label{lem:chain}
Let \(g\ge1\), let \(\delta\) be parallel to the boundary of \(S_{g,1}\), and let \(a\) be a nonseparating simple closed curve. For integers \(r\ge1\) and \(0\le m\le r(4g+2)\), the mapping class \(t_\delta^r t_a^{-m}\) is a product of right-handed twists about nonseparating curves.
\end{lemma}
\begin{proof}
Choose a chain \(c_1,\ldots,c_{2g}\) whose regular neighborhood fills \(S_{g,1}\) up to a boundary collar. Consecutive curves meet once and nonconsecutive curves are disjoint. In particular each \(c_i\) is nonseparating. The even-chain relation \cite[Proposition~4.12]{fm} gives
\begin{equation}\label{eq:chain}
               t_\delta^r=(t_{c_1}\cdots t_{c_{2g}})^{r(4g+2)} .
\end{equation}
Put \(u=c_1\) and mark \(m\) of the \(r(4g+2)\) occurrences of \(t_u\) in this word. Read from left to right, writing the prefix already read as \(Q t_u^j\), where \(j\) is the number of marked factors in that prefix. A marked factor increases \(j\) by one. For an unmarked factor \(t_v\), the conjugation identity \(t_u^j t_v=t_{t_u^j(v)}t_u^j\) appends one positive twist about a nonseparating curve to \(Q\). Starting with the empty prefix thus gives \(t_\delta^r=Q t_u^m\).

Cutting along \(u\) or along \(a\) gives a connected surface of genus \(g-1\) with three boundary components. By the classification of surfaces, a boundary-fixing orientation-preserving diffeomorphism of \(S_{g,1}\) carries \(u\) to \(a\). Conjugating the last identity by this diffeomorphism fixes \(t_\delta\) and takes \(Q\) to another product of right-handed twists about nonseparating curves. Right multiplication by \(t_a^{-m}\) gives the claim.
\end{proof}

For comparison, in genus at least three the two-boundary factorizations in the proof of the main theorem of Dalyan, Korkmaz and Pamuk \cite{dkp} contain arbitrarily high powers of a fixed positive word. Capping one boundary component preserves the nonseparating twist curves. Collecting occurrences of one of the twists in that word and conjugating as above then gives a positive factorization of \(t_\delta t_a^{-m}\) for every \(m\ge0\). Lemma~\ref{lem:chain} gives the finite estimate we use directly from a single chain.

\section{Proof of Theorem~\ref{thm:main}}\label{sec:proof}
Fix \(n\ge1\) and take the braid \(\gamma_n\) of \eqref{eq:braid}. Both full twists are pure, and \(\rho_7\) induces a seven-cycle. Thus \(L_n\) has one component.

\subsection{Stein fillings of the double and triple covers}\label{sec:fillings}
By Lemma~\ref{lem:lift}, the tail \(\Psi_d(\rho_7)\) is a product of \(6(d-1)\) right-handed twists about nonseparating curves. Equation~\eqref{eq:outer} with \(q=12n/d\) supplies the boundary twist, and \eqref{eq:inner} puts a negative exponent \(-18n\) on \emph{each} inner lift. The boundary twist is central in \(\Mod(S_d)\), and the inner twists mutually commute because their curves are disjoint. We may therefore group factors as follows, leaving the braid tail on the right.

In degree two \(S_2\cong S_{3,1}\) and the outer twist contributes \(t_\delta^{6n}\). Thus
\begin{equation}\label{eq:double}
       \Psi_2(\gamma_n)=
       \left(\prod_{i=1}^{2} \bigl(t_\delta^{3n}t_{u_i}^{-18n}\bigr)\right)\Psi_2(\rho_7).
\end{equation}
For each of the two factors, Lemma~\ref{lem:chain} applies with \(g=3\), \(r=3n\) and \(m=18n\), since \(18n\le(3n)(4\cdot3+2)=42n\).

In degree three \(S_3\cong S_{6,1}\) and the outer twist contributes \(t_\delta^{4n}\). This gives
\begin{equation}\label{eq:triple}
       \Psi_3(\gamma_n)=t_\delta^{n}
       \left(\prod_{i=1}^{3} \bigl(t_\delta^{n}t_{u_i}^{-18n}\bigr)\right)\Psi_3(\rho_7).
\end{equation}
For each of the three factors, use \(g=6\), \(r=n\) and \(m=18n\), for which \(18n\le n(4\cdot6+2)=26n\). The remaining \(t_\delta^n\) has the positive factorization \eqref{eq:chain}. Thus every twist left in \eqref{eq:double} and \eqref{eq:triple} after these substitutions is right-handed and has a nonseparating twist curve. Such a curve has nonzero homology class, since it meets a dual closed curve algebraically once. By Theorem~\ref{thm:stein} the two supported contact manifolds are Stein fillable. 

\subsection{The quasipositivity obstruction and the slice--Bennequin gap}\label{sec:gap}
Since \(e(D_j)=j(j-1)\) and \(e(\rho_7)=6\), Lemma~\ref{lem:sl} gives
\[
\begin{aligned}
 e(\gamma_n)&=12n(7\cdot6)-18n(6\cdot5)+6=6-36n,\\
 \slink(L_n)&=e(\gamma_n)-7=-36n-1 .
\end{aligned}
\]
This is less than \(-1\) for every \(n\ge1\). The second assertion of Lemma~\ref{lem:sl} therefore excludes a quasipositive braid representative of \emph{any} strand number in the transverse isotopy class of \(L_n\).

For every surface \(F\) as in Section~\ref{sec:contact} with boundary \(L_n\), the identity \(-\chi(F)=2g(F)-1\) yields
\[
                   -\chi(F)-\slink(L_n)=2g(F)+36n .
\]
Choosing \(F\) of minimum genus gives \(2g_4(L_n)-1-\slink(L_n)=2g_4(L_n)+36n\ge36n\). At \(n=1\) the self-linking number is \(-37\). The double cover answers part~(a) and the triple cover supplies the degree \(d>2\) in part~(b). Either cover, together with the strict inequality for this same transverse knot, answers part~(c). Allowing \(n\) to vary makes the gap unbounded while both filling conclusions continue to hold. This completes the proof of Theorem~\ref{thm:main}.

\end{document}